\documentclass[11pt]{article}
\usepackage{amsmath,amssymb,amsthm}
\numberwithin{equation}{section}
\usepackage[margin=1.1in]{geometry}
\usepackage{microtype}
\usepackage[hidelinks]{hyperref}
\newtheorem{theorem}{Theorem}[section]
\newtheorem{lemma}[theorem]{Lemma}
\newtheorem{proposition}[theorem]{Proposition}
\newtheorem{corollary}[theorem]{Corollary}
\theoremstyle{definition}
\newtheorem{definition}[theorem]{Definition}
\newtheorem{example}[theorem]{Example}

\usepackage{xcolor}

\hypersetup{
	colorlinks=true,
	linkcolor=black,
	citecolor=black
}

\newcommand{\secref}[1]{%
	\hyperref[#1]{\textcolor{red}{\ref*{#1}}}%
}

\newcommand{\thmref}[1]{%
	\hyperref[#1]{%
		\begingroup
		\setlength{\fboxsep}{1.5pt}%
		\fcolorbox{red}{white}{\ref*{#1}}%
		\endgroup
	}%
}
\NewDocumentCommand{\greencite}{o m}{%
	\begingroup
	\setlength{\fboxsep}{1.5pt}%
	\IfNoValueTF{#1}
	{\fcolorbox{green}{white}{\cite{#2}}}
	{\fcolorbox{green}{white}{\cite[#1]{#2}}}%
	\endgroup
}
\theoremstyle{remark}

\newcommand{\blue}{\mathrm B}
\newcommand{\green}{\mathrm G}
\title{Combinatorial Properties of Two-Color Partitions Whose Smallest Part Is Odd}
\author{Yong-Chao Shen\\
	School of Mathematics and KL-AAGDM, Tianjin University\\
	Tianjin 300350, China\\
	\texttt{yc\_s@tju.edu.cn}}
\date{}
\begin{document}
	\maketitle
	\begin{abstract}
		Recently, Andrews and El Bachraoui studied two-color partitions in which the
		smallest part \(s\) is odd and occurs in blue, and the even parts
		are distinct in each color. For each \(k\ge1\), we consider
		the family in which every blue even part is at least \(s+2k-1\).
		We construct sign-reversing involutions that prove positivity for
		the generating function weighted by \((-1)^e\), where \(e\) is the
		total number of even parts. We also obtain refined positivity results
		when the sign is determined separately by the number of green and blue even parts.
		For \(k=2\), we also prove positivity for the weight \((-1)^e\)
		when the smallest part  occurs at least twice
		or at least three times in blue. Also, by fixing the number of blue parts, we also
		give a combinatorial proof of a generating function identity of Andrews
		and El Bachraoui for arbitrary \(k\) and prescribed minimum multiplicity of \(s\) in blue.

	\end{abstract}
	
	\section{Introduction}
	An integer partition of a nonnegative integer $n$ is a
	weakly decreasing finite sequence
	$\lambda=(\lambda_1,\ldots,\lambda_\ell)$ of positive
	integers such that
	$\lambda_1+\cdots+\lambda_\ell=n$,
	with the empty partition allowed when $n=0$.
	For a general introduction to the theory of partitions,
	we refer the reader to \greencite{Andrews}.
	The integers \(\lambda_i\) are called the parts of \(\lambda\), and $\ell(\lambda)$  is called its length. We also write
	$\lambda=(1^{f_1(\lambda)},2^{f_2(\lambda)},\cdots)$,
	where $f_j(\lambda)$ denotes the multiplicity of
	the part $j$ in $\lambda$. A natural generalization of ordinary partitions is obtained by assigning colors to the parts. In particular, a two-color partition of \(n\) is a partition of \(n\) in which each part is assigned one of two colors, say blue and green, with parts of the same size but different colors regarded as distinct. Equivalently, a two-color partition can be represented by an ordered pair of ordinary partitions \((\beta,\gamma)\) satisfying \(|\beta|+|\gamma|=n\), where either partition may be empty. Various restrictions on the parity, multiplicity, and color of the parts give rise to interesting families of two-color partitions and related partition identities.
	
	Two-color partitions have attracted considerable attention in the theory of integer partitions, with studies focusing on partition identities, generating functions, and connections with other classes of partitions. For example, Andrews established several identities relating two-color partitions to ordinary partitions into parts not divisible by $4$, basis partitions, and partitions into distinct parts \greencite{AndrewsTwoColor}. Andrews and Uncu further studied sequences in overpartitions and their connections with two-color partitions \greencite{AndrewsUncu}.
	
	More recently, Andrews and El Bachraoui \greencite{AE1} studied two-color partitions in which the smallest part is odd, with restrictions on the colors of odd and even parts. They related the generating functions of several such partition families to mock theta functions and established identities connecting two-color partitions with overpartitions.  Chen and Zou \greencite{CZ} constructed bijections for one of these identities and a companion identity. Chen and Liu \greencite{CL} subsequently provided combinatorial proofs for further identities involving restricted two-color partitions and overpartitions. In \greencite{AE2}, Andrews and El Bachraoui considered two-color partitions in which even parts occur in only one color, while odd parts may occur in either color, and explored their connections with overpartitions and minimal excludants. Combinatorial proofs of several identities arising from this work were subsequently given by Chen, Zhao and Zou \greencite{CZZ}. In another direction, Andrews and El Bachraoui \greencite{AE} investigated inequalities for two-color partitions arising from the positivity of certain $q$-series.
	
	Throughout, we use the standard notation \greencite{GM}
	\[
	(a;q)_n=\prod_{j=0}^{n-1}(1-aq^j),\qquad
	(a;q)_0=1,\qquad (a;q)_\infty=\prod_{j\ge0}(1-aq^j),
	\]
	and $(a_1,\ldots,a_k;q)_n=\prod_{i=1}^k(a_i;q)_n$, including $n=\infty$. For nonnegative integers $a,b,c$, we use the
	$q$-multinomial coefficient
	\[
	\genfrac{[}{]}{0pt}{}{a+b+c}{a,b,c}_Q
	=
	\frac{(Q;Q)_{a+b+c}}
	{(Q;Q)_a(Q;Q)_b(Q;Q)_c}.
	\]
	
	In this paper, we consider the family of two-color partitions underlying the positive $q$-series studied by Andrews and El Bachraoui \greencite{AE}.
	
	\begin{definition}[{\greencite[Definition~2.1]{AE}}]
		\label{def:two-color}
		Let $k,m,n$ be positive integers. Denote by
		$\mathcal C(k,m,n)$ the set of pairs
		$\pi=(\beta,\gamma)$ of partitions of total size $n$,
		with the parts of $\beta$ colored blue and those
		of $\gamma$ colored green, satisfying the following
		conditions:
		\begin{enumerate}
			\item the smallest part $s=s(\pi)$ is odd
			and occurs at least $m$ times in blue;
			\item every blue even part is at least $s+2k-1$;
			\item even parts are distinct in each color,
			while odd parts may repeat.
		\end{enumerate}
	\end{definition}
	
	For \(\pi=(\beta,\gamma)\), let \(e_g(\pi)\) denote the number of green even parts, so that
	\[
	e_g(\pi)=\sum_{j\ge1} f_{2j}(\gamma).
	\]
	Let \(e_b(\pi)\) be the number of blue even parts and let \(\ell(\pi)\) be the total number of parts. Let
	\[
	C'(k,m,n)=\sum_{\pi\in\mathcal C(k,m,n)}(-1)^{e_b(\pi)+e_g(\pi)}.
	\]

 	Andrews and El Bachraoui conjectured
	coefficientwise nonnegativity for \(m=1\) and every \(k\ge1\)
	\greencite[Conjecture~2.8]{AE} and asked  for combinatorial proofs  \greencite{AE}. Banerjee, Bringmann and Keith
	\greencite{BBK} proved nonnegativity for \(5\le k\le10\).
	Chern and Wang \greencite{CW} proved strict positivity for every
	\(k\ge1\) using basic hypergeometric transformations.
	We give a combinatorial proof of the following theorem.
	
	\begin{theorem}[ {\greencite[Theorem~1.2]{CW}}]\label{thm:total-one}
		For all integers $k,n\geq1$, we have
		\[
		{C'(k,1,n)>0.}
		\]
		Equivalently, all coefficients of positive powers of $q$
		in the generating function
		\[
		\sum_{t\geq0}
		\frac{q^{2t+1}(q^{2t+2},q^{2t+2k};q^2)_\infty}
		{(q^{2t+1};q^2)_\infty^2}
		\]
		are strictly positive.
	\end{theorem}
	
	\begin{theorem}[{\greencite[Theorem~2.4]{AE}}]\label{thm:three}
		For every \(n\ge1\), \(C'(2,3,n)\ge0\). More precisely,
		\[
		C'(2,3,n)=0\quad(n=1,2),\qquad C'(2,3,n)>0\quad(n\ge3).
		\]
	\end{theorem}
	
	\begin{theorem}[{\greencite[Corollary~2.3(b)]{AE}}]\label{thm:four}
		For every \(n\ge1\), \(C'(2,2,n)\ge0\). More precisely,	\[C'(2,2,1)=0,\qquad C'(2,2,n)>0\quad(n\geq2).
		\]
	\end{theorem}

	%The nonnegative inequality is Theorem~2.4 and Corollary~2.5 of \cite{AE}.
	%	Section~\ref{sec:three} also identifies a positive fixed point for each \(n\ge3\).
	
	We also ask whether positivity persists when only the even parts of one color determine the sign.
	
	\begin{definition}\label{def:green}
		For positive integers $k,m,n$, let $A(k,m,n)$ denote the weighted count of partitions
		in $\mathcal C(k,m,n)$ according to the number of
		green even parts.
	\end{definition}
	
	Then
	\begin{align}
		\sum_{n\ge1} A(k,m,n)q^n
		&=\sum_{n\ge1}\sum_{\pi\in\mathcal C(k,m,n)}
		(-1)^{e_g(\pi)}q^n \notag\\
		&=\sum_{t\ge0}
		\frac{q^{m(2t+1)}
			(q^{2t+2},-q^{2t+2k};q^2)_\infty}
		{(q^{2t+1};q^2)_\infty^2}.
		\label{eq:greenGF}
	\end{align}
	
	\begin{theorem}
		For every \(n,k\ge1\), 	\[A(k,1,n)>0.
		\]
	\end{theorem}
	
	\begin{definition}\label{def:blue}
		For positive integers $k,m,n$, let $B(k,m,n)$ denote the weighted count of partitions
		in $\mathcal C(k,m,n)$ according to the number of
		blue even parts.
	\end{definition}
	
	Then
	\begin{align}
		\sum_{n\ge1} B(k,m,n)q^n
		&=\sum_{n\ge1}\sum_{\pi\in\mathcal C(k,m,n)}
		(-1)^{e_b(\pi)}q^n \notag\\
		&=\sum_{t\ge0}
		\frac{q^{m(2t+1)}
			(-q^{2t+2},q^{2t+2k};q^2)_\infty}
		{(q^{2t+1};q^2)_\infty^2}.
		\label{eq:blueGF}
	\end{align}
	\begin{theorem}
		For all \(k,m\ge1\) and \(n\ge m\), we have \(B(k,m,n)>0\).
	\end{theorem}

	For convenience, write $\mathcal C_k(n)=\mathcal C(k,1,n)$ and abbreviate $A(k,1,n)$, $B(k,1,n)$ and $C'(k,1,n)$ as $A_k(n)$, $B_k(n)$ and $D_k(n)$, respectively.
	
	For partitions weighted by the number of green even parts, we construct a sign-reversing involution by splitting off a suitable even part or merging it back. The case \(k>1\) is reduced to \(k=1\) by shifting the blue even parts. For partitions weighted by the number of blue even parts, we use exchanges involving even parts of the two colors and neighboring odd parts, with the fixed points admitting a positive combinatorial interpretation.
	
	For partitions weighted by the total number of even parts of both colors, we first apply the involution for green even parts and then construct further involutions on its fixed points to cancel those with negative sign. In the case \(k=1\), we also give a Ferrers diagram interpretation of the surviving objects, leading to a divisor formula.
	
	For general \(k\) and \(m\), we refine the generating function for
	\(C'(k,m,n)\) by fixing the number of blue parts. Summing over the number of blue parts yields the identity of
	Andrews and El Bachraoui \greencite[Section~2]{AE}. Its summation
	index \(r\) is the number of blue parts  after making \(m\) copies of the
	smallest part  set aside. The proof gives a common starting
	point for our involutions in the cases \((k,m)=(1,1),(2,3)\), and \((2,2)\).
	
	In section~\secref{sec:green}, we give a refinement of
	\(A_k(n)\) and prove \(A_k(n)\ge n\).
	In Section~\secref{sec:blue}, we give a refinement
	of \(B_k(n)\) and for every \(n\ge m\ge1\), we also show that
	\(B(k,m,n)\) is nondecreasing in \(k\) and is at least \(n-m+1\).
	In Section~\secref{sec:total}, we provide the combinatorial proof of  Theorem~\thmref{thm:total-one}
	and give the refinement by fixing the number of blue parts.
	In section~\secref{sec:three}, we provide the
	combinatorial proofs of Theorems~\thmref{thm:three}
	and~\thmref{thm:four}.
	
	\section{Weighting by green even parts}\label{sec:green}
	
	In this section, we investigate two-color partitions weighted by the number of green even parts. More precisely, we consider the weighted enumeration with prescribed numbers of blue odd parts, green odd parts, and blue even parts.
	
	\begin{definition}\label{def:refined-green}
		For a positive integer $k$ and nonnegative integers
		$a,b,c$, let $\mathcal C_{a,b,c}(k)$ denote the set of
		partitions in $\bigcup_{n\ge1}\mathcal C_k(n)$
		satisfying the following conditions:
		\begin{enumerate}
			\item the number of blue odd parts is $a+1$;
			\item the number of green odd parts is $b$;
			\item the number of blue even parts is $c$.
		\end{enumerate}
		The number of green even parts is unrestricted.
	\end{definition}
	
	\begin{theorem}\label{thm:green}
		For $k\ge1$ and $a,b,c\ge0$,
		\begin{equation}\label{eq:greenref}
			\sum_{\pi\in\mathcal C_{a,b,c}(k)}(-1)^{e_g(\pi)}q^{|\pi|}
			=q^{1+a+b+2kc+c(c-1)}\genfrac{[}{]}{0pt}{}{a+b+c}{a,b,c}_{q^2}.
		\end{equation}
		In particular, for each \(n\), among the partitions of \(n\) in \(\mathcal C_{a,b,c}(k)\), those with an even number of green even parts are at least as numerous as those with an odd number.

	\end{theorem}
	%	The fixed points of the involution used to prove Theorem~\ref{thm:green} yield the following stronger assertion than nonnegativity alone.
	%\begin{corollary}\label{cor:green}
	%	For all $k,N\ge1$, $A_k(N)\ge N$.
	%\end{corollary}
	\begin{proof}[Analytic proof]
		For $\pi\in\mathcal C_{a,b,c}(k)$, fix the smallest part $s=2t+1$, where $t\geq0$.
		Removing one blue part $2t+1$, there are 
		$a$ blue odd parts, $b$ green odd parts, $c$ distinct
		blue even parts, and some distinct
		green even parts.
		
		By the definition of $\mathcal C_{a,b,c}(k)$, we have
		\begin{align*}
			&\sum_{\pi\in\mathcal C_{a,b,c}(k)}
			(-1)^{e_g(\pi)}q^{|\pi|}\\
			&\quad=\sum_{t\geq0}q^{2t+1}
			\frac{q^{a(2t+1)}}{(q^2;q^2)_a}
			\frac{q^{b(2t+1)}}{(q^2;q^2)_b}
			\frac{q^{2c(t+k)+c(c-1)}}{(q^2;q^2)_c}
			(q^{2t+2};q^2)_\infty\\
			&\quad=
			\frac{q^{1+a+b+2kc+c(c-1)}}
			{(q^2;q^2)_a(q^2;q^2)_b(q^2;q^2)_c}
			\sum_{t\geq0}q^{2t(a+b+c+1)}
			(q^{2t+2};q^2)_\infty.
		\end{align*}
		
		By the $q$-binomial theorem, we have
		\begin{align*}
			&\sum_{t\geq0}q^{2t(a+b+c+1)}
			(q^{2t+2};q^2)_\infty\\
			&\quad=(q^2;q^2)_\infty
			\sum_{t\geq0}
			\frac{q^{2t(a+b+c+1)}}{(q^2;q^2)_t}\\
			&\quad=\frac{(q^2;q^2)_\infty}
			{(q^{2(a+b+c+1)};q^2)_\infty}\\
			&\quad=(q^2;q^2)_{a+b+c}.
		\end{align*}
		
		Consequently,
		\begin{align*}
			&\sum_{\pi\in\mathcal C_{a,b,c}(k)}
			(-1)^{e_g(\pi)}q^{|\pi|}\\
			&\quad=q^{1+a+b+2kc+c(c-1)}
			\begin{bmatrix}
				a+b+c\\ a,b,c
			\end{bmatrix}_{q^2}.
		\end{align*}
		
	\end{proof}
	
	\begin{proof}[Combinatorial proof]
		We only need to construct the involution for $k=1$, since the
		case $k>1$ can be reduced to this case by subtracting
		$2k-2$ from each blue even part. This transformation
		preserves the smallest part, the parameters $a,b,c$,
		and the sign of the partition, and is reversible
		by adding $2k-2$ to each blue even part. Moreover,
		it accounts for the factor $q^{(2k-2)c}$ in the
		generating function.
		
		For \(k=1\), set aside the green even parts and write the remaining
		parts in weakly increasing order as \(p_1,\ldots,p_L\), place blue
		parts before green parts of the same size. Thus \(p_1\) is blue and
		odd. Let \(g\) be the smallest green even part, with \(g=\infty\)
		if there is none. Then we have \(p_1<g\).
		
		Read \(p_1,\ldots,p_L\) from left to right. Find the first part $p_i$ such that $p_i>2$ if $i=1$,
		or such that $p_i-2>p_{i-1}$ or
		$p_i-2=p_{i-1}$ if $i\geq2$, where equality is
		allowed only when both parts are odd and their
		colors respect the prescribed order. If such a part exists, let \(D\) be the largest even integer
		in which it can be decreased under these conditions. %This test uses
		%	only the preceding part. The least possible value of \(p_1\) is \(1\).
		%	For \(i>1\), the least allowed difference \(p_i-p_{i-1}\) is \(1\)
		%when the two parts have different %parity. It is \(2\) when both are
		%	blue even or when a green odd part is followed by a blue odd part.
		%In all other cases it is \(0\).
		If no part can be decreased, let
		\(i=L+1\) and \(D=\infty\).
		
		We define the \(\Psi_k\) as follows.
		\begin{enumerate}
			\item If \(D<g\), replace \(p_i\) by \(p_i-D\) of the same color
			and insert a green part \(D\).
			\item If \(g\le D\) and \(g<\infty\), delete the green part \(g\)
			and replace \(p_{i-1}\) by \(p_{i-1}+g\) of the same color.
			When \(i=L+1\), this means adding \(g\) to the last part \(p_L\).
		\end{enumerate}

		%After splitting off \(D\), \(p_i\) becomes the first reducible part, and \(D\) is the smallest green even part. Its successor, if present, can be decreased by at least \(D\). Hence the second rule adds \(D\) back to \(p_i\).
		
		%Conversely, adding \(g\leq D\) to \(p_{i-1}\) makes it the first reducible part, with maximum decrease \(g\). Thus the two operations are inverse.
		
		%A split leaves a blue \(1\), while a merge at \(p_1\) produces a blue \(1+g\), smaller than every remaining green even part. 
		Clearly, the operations preserve the weight and \(a,b,c\), and change \(e_g\) by one. Hence they form a weight-preserving, sign-reversing involution.	For the fixed points, $D=g=\infty$,
		there are no green even parts, the first part
		is a blue $1$, and no part can be decreased by $2$.
		
		Let $F(q)$ be the generating function for these
		fixed points when $k=1$. Every partition with a blue $1$ and no green even
		parts can be obtained uniquely from a fixed point
		by increasing the successive gaps by nonnegative
		even integers. Hence
		\begin{align*}
			F(q)
			&=(q^2;q^2)_{a+b+c}
			\frac{q^{1+a+b+c(c+1)}}
			{(q^2;q^2)_a(q^2;q^2)_b(q^2;q^2)_c}\\
			&=q^{1+a+b+c(c+1)}
			\genfrac{[}{]}{0pt}{}{a+b+c}{a,b,c}_{q^2}.
		\end{align*}
		Hence, for any $k\geq1$,
		\[
		q^{(2k-2)c}F(q)
		=q^{1+a+b+2kc+c(c-1)}
		\genfrac{[}{]}{0pt}{}{a+b+c}{a,b,c}_{q^2}.
		\]
		
	\end{proof}
	
	\begin{example}\label{ex:green-split}
		Let \(k=2\) and \(\pi=((1,8),(1,6))\), with the blue parts listed first.
		Subtracting \(2k-2=2\) from the blue even part gives the ordered sequence
		\(1_{b},1_{g},6_{b}\). The last part can be decreased to
		\(2_{b}\), so \(D=4<g=6\). Splitting off a green \(4\) and recovering
		the shift on the blue even part gives
		\[
		((1,8),(1,6))\ \longleftrightarrow\ ((1,4),(1,4,6)).
		\]
		On the right the normalized sequence is \(1_{b},1_{g},2_{b}\).
		Here \(D=\infty\), and the smallest green even part is \(4\). The second
		rule adds this \(4\) to the last blue \(2\), recovering the original
		blue \(8\) after the shift is recovered. 
	\end{example}
	
	\begin{corollary}\label{cor:green}
		For all $k,n\ge1$, $A_k(n)\ge n$.
	\end{corollary}
	\begin{proof}
		For each \(1\le j\le n\), the partition with \(j\) blue ones and \(n-j\) green ones is fixed by \(\Psi_k\). Every fixed point has positive green-even sign.
	\end{proof}
	
	\section{Weighting by blue even parts}\label{sec:blue}

	In this section, we investigate two-color partitions
	weighted by the number of blue even parts and has fixed length.
	\begin{definition}\label{def:refined-blue}
		For a positive odd integer $s$ and a positive integer
		$\ell$, let $\mathcal C_k(n;s,\ell)$ denote the set of
		partitions in $\mathcal C_k(n)$ with smallest part $s$
		and length $\ell$.
	\end{definition}
	
	\begin{definition}	Let $\mathcal F_k(n;s,\ell)$ denote the subset of
		$\mathcal C_k(n;s,\ell)$ satisfying the following
		conditions:
		\begin{enumerate}
			\item every even part is smaller than $s+2k-1$;
			\item no green odd part $u\geq s+2k-2$ occurs
			together with a blue part $u+2$.
		\end{enumerate}
		Moreover, we write
		\[
		\mathcal F_k(n)=
		\bigcup_{\substack{s\geq1,\ s\text{ odd}\\ \ell\geq1}}
		\mathcal F_k(n;s,\ell).
		\]
	\end{definition}
	
	\begin{theorem}\label{thm:blue}
		For $k,n,\ell\ge1$ and any positive odd integer $s$,
		\begin{equation}\label{eq:blueref}
			\sum_{\pi\in\mathcal C_k(n;s,\ell)}(-1)^{e_b(\pi)}
			=|\mathcal F_k(n;s,\ell)|.
		\end{equation}
		Thus, for fixed \(n,s,\ell\), the excess of partitions with an even number of blue even parts over those with an odd number is exactly \(\lvert\mathcal F_k(n;s,\ell)\rvert\).
	\end{theorem}
	
	\begin{proof}[Analytic proof]
		For $\pi\in\mathcal C_k(n;s,\ell)$,	fix a positive odd integer $s$ and let $h=s+2k-1$.
		We use $z$ to keep track of the number of parts.
		By the definition of $\mathcal C_k(n;s,\ell)$, we have
		\begin{align*}
			&\sum_{n,\ell\geq1}
			\sum_{\pi\in\mathcal C_k(n;s,\ell)}
			(-1)^{e_b(\pi)}z^\ell q^n\\
			&\quad=
			\frac{zq^s(-zq^{s+1};q^2)_\infty
				(zq^h;q^2)_\infty}
			{(zq^s;q^2)_\infty^2}\\
			&\quad=
			\frac{zq^s(-zq^{s+1};q^2)_{k-1}
				(z^2q^{2h};q^4)_\infty}
			{(zq^s;q^2)_\infty^2}\\
			&\quad=
			\frac{zq^s(-zq^{s+1};q^2)_{k-1}}
			{(zq^s;q^2)_k(zq^s;q^2)_{k-1}}
			\prod_{j\geq0}
			\frac{1-z^2q^{2h+4j}}
			{(1-zq^{h+2j-1})(1-zq^{h+2j+1})}\\
			&\quad=
			\frac{zq^s(-zq^{s+1};q^2)_{k-1}}
			{(zq^s;q^2)_k(zq^s;q^2)_{k-1}}
			\prod_{j\geq0}
			\left(
			\frac{1}{1-zq^{h+2j-1}}
			+\frac{1}{1-zq^{h+2j+1}}-1
			\right).
		\end{align*}
		
		Here the factor $zq^s$ accounts for one blue part $s$,
		and $(-zq^{s+1};q^2)_{k-1}$ accounts for distinct
		green even parts smaller than $h$.
		The factors $(zq^s;q^2)_k^{-1}$ and
		$(zq^s;q^2)_{k-1}^{-1}$ account for blue odd parts
		smaller than $h+1$ and green odd parts smaller than
		$h-1$, respectively.
		
		Moreover, for each $j\geq0$, the factor
		\[
		\frac{1}{1-zq^{h+2j-1}}
		+\frac{1}{1-zq^{h+2j+1}}-1
		\]
		accounts for green odd parts $h+2j-1$ and blue odd
		parts $h+2j+1$, which may repeat but cannot occur at the same time.
		
		Thus, by the definition of $\mathcal F_k(n;s,\ell)$,
		we obtain
		\[
		\sum_{n,\ell\geq1}
		\sum_{\pi\in\mathcal C_k(n;s,\ell)}
		(-1)^{e_b(\pi)}z^\ell q^n
		=
		\sum_{n,\ell\geq1}
		|\mathcal F_k(n;s,\ell)|z^\ell q^n.
		\]
		Comparing the coefficients of $z^\ell q^n$ on both
		sides completes the proof.
	\end{proof}

	\begin{proof}[Combinatorial proof]For $\pi=(\beta,\gamma)$, let $h=s(\pi)+2k-1$.
		Let $e$ be the smallest even part of either color
		that is at least $h$, if there is no such part, let \(e=\infty\). Let $p$ be the smallest
		even integer at least $h$ such that $p-1$ is a
		green part and $p+1$ is a blue part. If there is no such integer, let \(p=\infty\).

		We define the \(\Phi(\pi)\) as follows.
		\begin{enumerate}
			\item If \(e\le p\) and \(e\) occurs in only one color, change its color.
			\item If \(e\le p\) and \(e\) occurs in both colors, replace the green
			\(e\) and the blue \(e\) by a green \(e-1\) and a blue \(e+1\).
			\item If \(p<e\), replace one green \(p-1\) and one blue \(p+1\) by a
			green \(p\) and a blue \(p\).
		\end{enumerate}
		Each operation preserves the weight, total length,
		smallest part, and the restrictions on parts.
		The first operation makes $e$ and $p$ unchanged,
		while the second and third operations transform
		$e\leq p$ into $p<e$ and vice versa. Thus $\Phi$
		is a sign-reversing involution. Its fixed points
		are precisely the partitions with $e=p=\infty$,
		namely the members of $\mathcal F_k(n;s,\ell)$,
		all of which have positive sign.
	\end{proof}
	
	\begin{example}
		Let \(k=2\) and \(\pi=((3,6,7),(5,6))\), with blue parts in first.
		Here \(s=3\), \(h=6\), and \(e=p=6\). The second operation gives
		\[
		((3,6,7),(5,6))\ \longleftrightarrow\ ((3,7,7),(5,5)).
		\]
		On the right, $e=\infty$ and $p=6$, so the third
		operation recovers the original partition.
	\end{example}
	
%	The involution \(\Phi\) also preserves the multiplicity of the
%	smallest part \(s\) in blue. A color change affects only an even part,
%	and the only blue odd part inserted or removed has size at least
%	\(h+1=s+2k>s\). Thus the identity in Theorem~\ref{thm:blue}
%	continues to hold when both sides are restricted to partitions
%	with a prescribed number of blue copies of \(s\), or with at least
%	\(m\) such copies.
	
	\begin{corollary}\label{cor:blue}
		For all integers \(n\ge m\ge1\),
		\[
		n-m+1\le B(1,m,n)\le B(2,m,n)\le B(3,m,n)\le\cdots .
		\]
	\end{corollary}
	
	\begin{proof}
		By the definition of \(\Phi\), \(B(k,m,n)\) counts the members of
		\(\mathcal F_k(n)\) whose smallest part occurs at least \(m\) times
		in blue. Since \(\mathcal F_k(n)\subseteq\mathcal F_{k+1}(n)\),
		these restricted sets are nested as well.
		For each \(m\le j\le n\), the partition
		\(\bigl((1^j),(1^{n-j})\bigr)\) belongs to the restricted set for
		\(k=1\). These \(n-m+1\) partitions give the lower bound.
	\end{proof}
	
	%	\begin{remark}
		%	Fixing the numbers of blue odd, green odd, and green even parts need
		%	not give a nonnegative signed count. For \(k=2\) and \(N=9\), impose
		%	one blue odd part and no green parts. The possible blue partitions are
		%	\((9)\), \((1,8)\), and \((3,6)\), whose signs sum to \(-1\).
		%	\end{remark}
	
	\section{Weighting by all even parts}\label{sec:total}
	
	In this section, we prove Theorem~\thmref{thm:total-one} first for \(k\ge2\) and then for \(k=1\). For \(k=1\) we give two proofs. The first needs to use two lemmas that are also applied in Section~\thmref{sec:three}. The second gives a Ferrers diagram interpretation of the fixed points of the involution introduced in Section~\thmref{sec:green}.
	\subsection{The case \texorpdfstring{\(k\ge2\)}{k at least 2}}
	Apply the involution \(\Psi_k\) from Section~\ref{sec:green}. It preserves \(e_b\) and changes the parity of $e_g$, so every non-fixed point also cancels under \((-1)^{e_b+e_g}\). It remains that  we only need to discuss the fixed points of \(\Psi_k\).
	
	\begin{lemma}\label{lem:fixed-points}
		Every fixed point of $\Psi_k$ contains a
		blue part $1$. Moreover, there is a nonnegative
		integer $d$ such that, for each $1\leq j\leq d$,
		the decomposition selects one of the following configurations:
		\[
		E_j=(2k+2j-2)_{b},\qquad
		P_j=\bigl((2j+1)_{b},(2j-1)_{g}\bigr).
		\]
		If the even part in \(E_j\) occurs, select it. Otherwise select one copy of each member of \(P_j\). After removing the initial blue \(1\) and the selected configurations, the remaining parts are arbitrary blue and green odd parts of size at most \(2d+1\). With this convention the decomposition is unique.
	\end{lemma}
	
	\begin{proof}
		Under the ordering used in the involution \(\Psi_k\), the blue even part \(2k+2j-2\) has normalized size \(2j\). We therefore group it with the odd parts of size \(2j+1\).
		
		The first group contains a blue $1$. Since every
		successive part in a fixed point is as small as
		its position permits, no group can be skipped.
		A new group $j$ can start with the blue even part
		$2k+2j-2$. If it starts with a blue odd part
		$2j+1$, the preceding group must end with a green
		odd part $2j-1$; otherwise, a smaller blue odd
		part would be allowed. A green odd part cannot
		start a new group.
		
		Thus each group provides its prescribed choice among
		$E_j$ and $P_j$. The last nonempty group determines
		$d$, and the remaining odd parts have size at most
		$2d+1$. The decomposition is unique, since $E_j$
		is chosen whenever its even part occurs.
		Conversely, every partition of this form is fixed by the involution.
	\end{proof}
	
	For the two configurations at index \(j\), we have
	\[
	|E_j|-|P_j|=(2k+2j-2)-\bigl((2j+1)+(2j-1)\bigr)=2(k-1-j).
	\]
	Thus \(j=k-1\) gives an exchange of equal weight whenever that index exists. If \(1\le d\le k-2\), every \(E_j\) weighs more than \(P_j\), and extra odd parts must supply the difference.
	
	\medskip
	\noindent\textbf{Case 1: $d\geq k-1$.}
	
	For $j=k-1$, the two configurations have equal
	weight:
	\[
	|E_{k-1}|=4k-4
	=(2k-1)+(2k-3)=|P_{k-1}|.
	\]
	Applying the selection rule of Lemma~\ref{lem:fixed-points}, we interchange
	\[
	(4k-4)_{b}
	\longleftrightarrow
	\bigl((2k-1)_{b},(2k-3)_{g}\bigr).
	\]
	This preserves the total weight and changes the parity of the
	number of even parts. Therefore it is  a
	sign-reversing involution.
	
	\medskip
	\noindent\textbf{Case 2. \(1\le d\le k-2\).}
	Set aside one blue \(1\) and the prescribed configurations
	at indices \(1,\ldots,d\). Let \(F\) be the multiset of the
	remaining odd parts. We consider the indices \(j=d,d-1,\ldots,1\).
	At step \(i=d+1-j\), we have
	\[
	|E_j|-|P_j|=2t,\qquad t=k-d-2+i\ge i.
	\]
	We shall choose a multiset \(M_i\) of colored odd parts
	and make the first possible exchange
	\[
	E_j\longleftrightarrow P_j\cup M_i.
	\]
	%If the configuration at \(j\) is \(E_j\), the exchange is always
	%possible. If it is \(P_j\), we check whether the unreserved
	%parts of \(F\) contain \(M_i\).
	
	A type consists of an odd size and a color. Order the types by
	\[
	1_{b}<1_{g}<3_{b}<3_{g}<\cdots.
	\]
	Initially no type is excluded and no copy is reserved.
	Each unsuccessful step excludes one type, so at most \(i-1\)
	types have been excluded before step \(i\).
	
	\smallskip
	\noindent\emph{Choice of \(M_i\).}
	Let \(a_\chi\) be the least type that has not been excluded.
	Both colors of every odd size smaller than \(a\) have been
	excluded. Thus
	\[
	a-1\le i-1,\qquad a\le i.
	\]
	Write
	\[
	t-i=ma+v,\qquad 0\le v<a,\qquad r=i+v.
	\]
	Consider the pairs \((x_{b},y_{g})\) with
	\[
	x+y=2r,\qquad a\le x,y\le 2i-1,\qquad x,y\text{ odd}.
	\]
	The possible values of \(x\) are the odd integers in
	\[
	\max\{a,2r-2i+1\}\le x\le\min\{2i-1,2r-a\}.
	\]
	Thus the number of pairs is
	\[
	\min\{r-a+1,\,2i-r\}
	=\min\{i+v-a+1,\,i-v\}
	\ge i-a+1.
	\]
	Since distinct pairs use disjoint colored types, at least one of the candidate pairs avoids all excluded types. Choose such a pair
	with the least \(x\), and let
	\[
	M_i=(a_\chi)^{2m}\cup\{x_{b},y_{g}\}.
	\]
	Then
	\[
	|M_i|=2ma+2r=2t,\qquad \max M_i\le 2i-1.
	\]
	
	If \(E_j\) occurs, replace it by \(P_j\), add \(M_i\) to \(F\), and stop. If \(P_j\) occurs and \(F\) contains enough parts that have not been set aside to form \(M_i\), replace \(P_j\) by \(E_j\), remove those parts from \(F\), and stop. Otherwise, let \(\tau_i\) be the first type in the given order for which \(F\) does not contain enough parts that have not been set aside to form \(M_i\). For each type before \(\tau_i\), set aside exactly as many copies as are needed for \(M_i\). Do not use \(\tau_i\) when choosing any later \(M_j\), and move on to the next step. In each later check, use only the parts of \(F\) that have not been set aside. If no exchange can be made, leave the partition unchanged.

	%Otherwise, let \(\tau\) be the first type for which \(F\) has
	%fewer unreserved copies than \(M_i\) requires. Exclude \(\tau\)
	%from all subsequent choices of \(M_i\). For %each type preceding
	%\(\tau\), reserve from the currently unreserved copies exactly
	%the number required by \(M_i\). Proceed to the next index.
	%If no exchange occurs, leave the partition fixed.

	%Suppose the exchange occurs at step \(i\). At each earlier
	%step, the copies reserved before the first deficient type
	%remain in \(F\), and the multiplicity of that deficient type
	%is unchanged, since \(M_i\) avoids it. Thus, on applying the
	%rule again, each earlier step finds the same first deficient
	%type and reserves the same multiplicities. Step \(i\) therefore
	%selects the same \(M_i\). The copies added in a split are
	%available for the reverse merge, and a merge is reversed by
	%splitting \(E_j\).
	
	If a test fails, exclude the first deficient type from subsequent choices and reserve the required copies of all preceding types. These records are preserved by later exchanges, since subsequent choices avoid excluded types and use only unreserved copies. Thus, upon a second application, the same first successful step and the same \(M_i\) are recovered, so the exchange is reversed. If no exchange succeeds, the partition remains fixed. Hence the map is an involution.
	
	Finally, since
	\[
	|P_j|+|M_i|=|E_j|,
	\qquad \max M_i\leq 2i-1\leq 2d+1,
	\]
	each exchange preserves the total weight and the fixed-point structure, while changing the parity of the
	number of even parts. If no exchange is made, every configuration must be \(P_j\), since any \(E_j\) could be split. Thus every remaining partition has only odd parts and has positive sign.

	Hence every  fixed point has no even parts.
	When $d=0$, the surviving partitions are precisely
	\[
	\bigl((1^u)_{b},(1^{n-u})_{g}\bigr),
	\qquad 1\leq u\leq n.
	\]
	There are $n$ such partitions, all with positive sign.
	Consequently,
	\[
	{D_k(n)\geq n,\qquad k\geq2.}
	\]
	For $k=2$, in case 1, all fixed points with \(d\geq1\) cancel in pairs. Hence \(D_2(n)=n\).
	
	\begin{example}\label{ex:total-skip}
		Let \(k=4\) and \(\pi=((1,5,8),(3))\). This is a fixed point of
		\(\Psi_4\) with \(d=2\). After setting aside the initial blue \(1\),
		its configurations are \(P_2=(5_{b},3_{g})\) and \(E_1=8_{b}\).
		At \(j=2\), replacing \(P_2\) by a blue \(10\) requires an extra blue
		\(1\) and an extra green \(1\). The only blue \(1\) has been set aside,
		so we exclude its type and proceed to \(j=1\). At this step
		\(P_1=(3_{b},1_{g})\) and \(M=(3_{b},1_{g})\)
		has the required weight \(4\). The exchange gives
		\[
		((1,5,8),(3))\ \longleftrightarrow\ ((1,3,3,5),(1,1,3)).
		\]
		On the right there is still no extra blue \(1\) at \(j=2\).
		At \(j=1\), setting aside \(P_1\) leaves one copy of \(M\); together
		they merge into a blue \(8\). Both partitions have weight \(17\),
		and their numbers of even parts are \(1\) and \(0\).
	\end{example}
	
	\subsection{Refinement by the number of blue parts}\label{sec:pairtools}
	Fix the number \(d\) of blue parts and write the smallest part as \(s=2h+1\). Each blue part contributes \(s\) to its minimum weight, so their common contribution is \(ds=d+2dh\). The first lemma records the blue parts above this base weight. The second acts on the remaining pairs \((h,G)\), where every green part is at least \(2h+1\). Together they give the signed generating function for partitions with exactly \(d=r+m\) blue parts.
	
	Let \(m\ge0\) and \(L\ge1\) be integers, and let $\delta$ be a positive odd integer.
	Consider $m$ parts of two types:
	\[
	L+2z \quad\text{(unrestricted multiplicity)},
	\qquad
	L+\delta+2z \quad\text{(at most one for each $z\geq0$)}.
	\]
	We call the parts of the second type marked parts.
	
	\begin{lemma}\label{lem:seq}There is a weight-preserving bijection between these
		$m$ parts and pairs $(U,S)$, where $U$ is a partition
		into even parts at most $2m$ and $
		S\subseteq\{\delta,\delta+2,\ldots,\delta+2m-2\}.$
		The number of marked parts is \(|S|\), and the weight is
		\[
		mL+|U|+\sum_{x\in S}x.
		\]
	\end{lemma}
	\begin{proof}
		Arrange the parts in nondecreasing order of $z$,
		placing unmarked parts before marked parts when their
		parameters are equal. Let $\epsilon_i$ be $1$ if the $i$-th part is marked
		and $0$ otherwise, and write its parameter as $z_i$.
		Let $
		u_i=z_i-\sum_{j<i}\epsilon_j, u_0=0.$
		Then
		\[
		0\leq u_1\leq u_2\leq\cdots\leq u_m.
		\]
		Insert $u_i-u_{i-1}$ copies of $2(m-i+1)$ in $U$, and insert
		$\delta+2(m-i)$ in $S$ whenever $\epsilon_i=1$.
		Consequently,
		\[
		|U|=2\sum_{i=1}^m u_i,
		\qquad
		\sum_{i=1}^m(L+2z_i+\delta\epsilon_i)
		=mL+|U|+\sum_{x\in S}x.
		\]
		Conversely, $U$ determines the successive differences
		$u_i-u_{i-1}$, while $S$ determines the $\epsilon_i$.
		Thus all the original parts can be recovered uniquely.
	\end{proof}
	%	We repeatedly use the following operation: choose the
	%	smallest size $x$ for which an exchange is possible.
	%	If a marked part of size $x$ occurs, move it to the
	%	unrestricted component and remove its mark; otherwise,
	%	move one copy from the unrestricted component to the
	%	other and mark it. This operation preserves weight,
	%	reverses the sign, and is an involution.
	
	\begin{lemma}\label{lem:auxiliary}
		Fix $d\geq1$. Consider pairs $(h,G)$, where $h\geq0$,
		all parts of $G$ are at least $2h+1$, odd parts may
		repeat, and even parts are distinct. Give such a pair
		weight and sign
		\[
		w(h,G)=2dh+|G|,
		\qquad
		\operatorname{sgn}(h,G)=(-1)^{e_g},
		\]
		where $e_g$ counts the even parts of the green partition $G$. There is a weight-preserving sign-reversing involution whose fixed points are exactly the pairs with $h=0$ and every part of $G$ smaller than $2d$.
	\end{lemma}
	
	\begin{proof}
		Represent \(2dh\) by \(h\) copies of \(2d\) in a partition \(H\). Enlarge the set of pairs so that parts can be transferred between \(G\) and \(H\). The first involution will recover the original pairs as its fixed points, and the second will yield the desired upper bound on the green parts.
		
		Let $G$ be a partition in which odd parts may repeat and even parts are distinct. Mark every even part of
		$G$. Let $H$ be a partition whose even parts are at least
		$2d$ and may repeat, while its odd parts are at least
		$2d+1$ and are distinct. Mark every odd part of $H$.
		
		The weight and sign of $(G,H)$ are defined by
		\[
		|G|+|H|,\qquad (-1)^{e_g+o(H)},
		\]
		respectively, where $e_g$ and $o(H)$ denote the
		numbers of even parts in $G$ and odd parts in $H$.
		
		We construct two sign-reversing involutions, $I$ and $J$.
		
		\smallskip
		\noindent
		\emph{The first involution $I$.}
		
		Fix $h=\ell(H)$,
		apply Lemma~\ref{lem:seq} to $H$, taking $
		m=h$, $L=2d$, $\delta=1$. We obtain
		$	H\longleftrightarrow(V,T),$
		where $V$ is a partition into even parts at most $2h$ and $
		T\subseteq\{1,3,\ldots,2h-1\}$.
		Moreover,
		\[
		|H|=2dh+|V|+\sum_{x\in T}x.
		\]

		Choose the smallest size $x$ among the even parts of
		$V$ and the marked even parts of $G$ of size at most
		$2h$, and the odd parts of
		$G$ of size at most $2h-1$ and the elements of $T$ .
		
		If $x$ is even, move it from $G$ to $V$ and remove
		its mark if it occurs in $G$; otherwise, move one
		copy from $V$ to $G$ and mark it.
		
		If $x$ is odd, move it from $T$ to $G$ and remove
		its mark if it occurs in $T$; otherwise, move one copy from
		$G$ to $T$ and mark it.
		
		If no such $x$ exists, leave the object unchanged.
		
		Each exchange preserves weight and reverses the sign.
		It also preserves $h$, since $H$ is recovered from
		$(V,T)$ with exactly $h$ parts.
		
		At a fixed point, both $V$ and $T$ are empty, and
		$G$ has no parts of size at most $2h$. Hence
		\begin{equation}\label{eq:aux-I-fixed}
			H=((2d)^h),\qquad
			\text{every part of }G\text{ is at least }2h+1.
		\end{equation}
		Thus the fixed points of $I$ are precisely the original
		objects $(h,G)$.
		
		\smallskip
		\noindent
		\emph{The second involution $J$.}
		
		Now work directly with the parts of $G$ and $H$.
		Choose the smallest size $x\geq2d$ among the marked
		even parts of $G$,  the odd parts of $G$, the even parts of $H$, and the marked
		odd parts of $H$.
		
		If $x$ is even, move it from $G$ to $H$ and remove
		its mark if it is marked in $G$; otherwise, move one
		copy from $H$ to $G$ and mark it.
		
		If $x$ is odd, move it from $H$ to $G$ and remove
		its mark if it is marked in $H$; otherwise, move one
		copy from $G$ to $H$ and mark it.
		
		If no such $x$ exists, leave the pair unchanged.
		
		At a fixed point, $H$ must be empty, and $G$ can have
		no part of size at least $2d$. Thus
		\begin{equation}\label{eq:aux-J-fixed}
			H=\varnothing,\qquad
			\text{every part of }G\text{ is smaller than }2d.
		\end{equation}
		In particular, every fixed point of $J$ is also fixed
		by $I$, since \eqref{eq:aux-J-fixed} implies \eqref{eq:aux-I-fixed} with $h=0$.
		Therefore
		\[
		\operatorname{Fix}(J)\subseteq\operatorname{Fix}(I),
		\]
		where $\operatorname{Fix}(J)$ and $\operatorname{Fix}(I)$
		denote the sets of fixed points of $J$ and $I$, respectively.
		\smallskip
		\noindent

		\emph{Combining the two involutions.}
		
		For each fixed weight, form a two-colored graph whose
		vertices are the objects, with edges corresponding to
		the pairs interchanged by $I$ and $J$, respectively.
		Since $\operatorname{Fix}(J)\subseteq\operatorname{Fix}(I)$,
		every nontrivial path has both endpoints fixed by $I$.
		Its edges alternate between $J$ and $I$, beginning
		and ending with a $J$-edge. Hence each such path has
		odd length, and its endpoints have opposite signs.
		
		Pair the endpoints of each path. This defines a
		sign-reversing involution on $\operatorname{Fix}(I)$,
		whose fixed points are precisely $\operatorname{Fix}(J)$.
		
		By \eqref{eq:aux-J-fixed}, the surviving objects satisfy
		\[
		h=0,\qquad
		\text{every part of $G$ is less than }2d.
		\]
	\end{proof}
	
	\begin{proposition}\label{prop:fixed-blue}
		For integers \(k,m\ge1\) and \(r\ge0\), we have
		\begin{equation}\label{eq:fixed-blue}
			\sum_{n\ge1}
			\sum_{\substack{\pi=(\beta,\gamma)\in\mathcal C(k,m,n)\\
					\ell(\beta)=r+m}}
			(-1)^{e_b(\pi)+e_g(\pi)}q^n
			=
			q^{r+m}
			\frac{(q^{2r+2};q^2)_{m-1}(q^{2k-1};q^2)_r}
			{(q;q^2)_{r+m}}.
		\end{equation}
	\end{proposition}
	
	\begin{proof}
		Let \(d=r+m\) and  the smallest part be \(s=2h+1\).
		Set aside \(m\) blue copies of \(s\), each of the remaining \(r\)
		blue parts has the form \(s+2z\) or \(s+2k-1+2z\), with \(z\ge0\).
		The parts of the second form are distinct. By Lemma~\thmref{lem:seq},
		let \(L=s\) and \(\delta=2k-1\), these parts determine a partition
		\(U\) into even parts at most \(2r\) and a set
		\[
		S\subseteq\{2k-1+2j:0\le j<r\}.
		\]
		Write \(G=\gamma\). In terms of \((U,S,h,G)\), the weight and sign are
		\[
		d+2dh+|U|+\sum_{x\in S}x+|G|,
		\qquad (-1)^{|S|+e_g},
		\]
		where \(e_g\) is the number of even parts of \(G\).
		
		For each fixed \(U,S\), apply Lemma~\thmref{lem:auxiliary} to \((h,G)\).
		At a fixed point, \(h=0\) and every green part is smaller than \(2d\).
		The green odd parts may repeat, and the green even parts are distinct
		and each contribute a factor of \(-1\) to the sign. Thus the signed
		generating function for the fixed points is
		\[
		q^d\,
		\frac{1}{(q^2;q^2)_r}\,
		(q^{2k-1};q^2)_r\,
		\frac{(q^2;q^2)_{d-1}}{(q;q^2)_d},
		\]
		where the last three factors account for \(U\), \(S\), and \(G\),
		respectively. Since \(d=r+m\), cancellation gives
		\eqref{eq:fixed-blue}.
	\end{proof}
	
	Summing \eqref{eq:fixed-blue} over \(r\ge0\) recovers the
	transformation of Andrews and El Bachraoui \greencite[Section~2]{AE}.
	Indeed,
	\[
	\frac{(q^{2k-1};q^2)_r}{(q;q^2)_{r+m}}
	=
	\frac{1}{(q;q^2)_{k-1}}
	\begin{cases}
		\displaystyle\frac{1}{(q^{2r+2k-1};q^2)_{m-k+1}},
		& m\ge k,\\[6pt]
		(q^{2r+2m+1};q^2)_{k-m-1}, & m<k .
	\end{cases}
	\]
	
	\subsection{The case \texorpdfstring{\(k=1\)}{k=1}}\label{sec:k-one}
	\begin{proof}[First proof]
		Fix \(r\ge0\) and apply the construction in the proof of
		Proposition~\thmref{prop:fixed-blue} with \(k=m=1\).
		At a fixed point of its first involution, \(h=0\), the parts of \(U\)
		are even and at most \(2r\), \(S\subseteq\{1,3,\ldots,2r-1\}\),
		and every green part is at most \(2r+1\).
		
		Select the smallest $x\leq 2r$ occurring in $U$, $S$,
		or $G$. If $x$ is even, move the marked part of size
		$x$ from $G$ to $U$ and remove its mark, if it occurs
		in $G$; otherwise, move one copy from $U$ to $G$ and
		mark it. If $x$ is odd, move the marked part from $S$
		to $G$ and remove its mark, if $x\in S$; otherwise,
		move one copy from $G$ to $S$ and mark it. In each case one copy is transferred. The chosen size remains the smallest size for which an exchange is possible, and the marked status of its copy is reversed. Hence the exchange is a weight-preserving involution that changes the sign and stays within the fixed points of the first stage.
		
		If no such \(x\) exists, \(U=S=\varnothing\) and \(2r+1\) is the only possible green part size. Recovering \(B\) by Lemma~\thmref{lem:seq}, we obtain precisely the positive fixed points
		\[
		(B,G)=\bigl((1^{r+1}),((2r+1)^j)\bigr),\qquad r,j\ge0 .
		\]
		This includes \(r=0\), when \(U,S\) are empty from the outset. The weight condition is
		\[
		n=r+1+j(2r+1)\quad\Longleftrightarrow\quad 2n-1=(2r+1)(2j+1).
		\]
		Each positive divisor \(2r+1\) of \(2n-1\) determines \(j\) uniquely. Consequently \(D_1(n)=d(2n-1)>0\).
	\end{proof}
	
	\begin{proof}[Second proof of Ferrers diagram]
		For $\pi$,	fix the number \(r+1\) of blue parts and set aside one smallest blue part \(s\).
		Apply Lemma~\thmref{lem:seq} to the other \(r\) blue parts with \(L=s\) and \(\delta=1\).
		We can obtain the weakly increasing sequence \(0\le u_1\le\cdots\le u_r\) and the set
		\(S\subseteq\{1,3,\ldots,2r-1\}\) from its proof. Use
		\[
		s,\quad s+2u_1,\quad\ldots,\quad s+2u_r
		\]
		as the new blue parts and keep all green parts. Denote the resulting partition by
		\(\widetilde\pi\). The inverse in the lemma recovers \(\pi\) from \((\widetilde\pi,S)\), and
		\[
		|\pi|=|\widetilde\pi|+\sum_{x\in S}x,\qquad
		\operatorname{sgn}(\pi)=(-1)^{|S|+e_g(\widetilde\pi)}.
		\]
		Fix \(S\) and apply \(\Psi_1\) from Section~\thmref{sec:green} to \(\widetilde\pi\).
		It preserves the number of blue odd parts, and here all blue parts are odd.
		At a fixed point all parts are odd. In weakly increasing order, with blue
		before green at a tie, the first part is a blue \(1\). Each part is as small as possible in its position. Thus, its size increases by 2 only when a green part is followed by a blue part.
		
		Delete the initial blue \(1\) and read the colors of the remaining parts as
		a word \(\omega\) with \(r\) blue and \(b\) green letters. Make a cut between
		each green letter and its immediate blue successor. Number the cuts from
		left to right. Let \(A_i,B_i\) count the blue and green letters, respectively,
		to the right of the \(i\)-th cut. If there are \(m\ge1\) cuts, then
		\[
		r>A_1-1>\cdots>A_m-1\ge0,\qquad
		b>B_1>\cdots>B_m\ge0 .
		\]
		Between consecutive cuts there is at least one letter of each color.
		Thus these sequences are strictly decreasing and give the Frobenius arm
		and leg lengths of a Ferrers diagram \(\mathcal D\). Its \(i\)-th diagonal
		cell has \(A_i-1\) cells to its right and \(B_i\) below it. The diagram fits
		inside a rectangle with \(b\) rows and \(r\) columns.
		
		Conversely, take any diagram in this rectangle. Its arms and legs recover
		\(A_i,B_i\). To the left of the \(i\)-th cut, there are \(r-A_i\) blue letters and \(b-B_i\) green letters. These counts determine the color composition of each segment, with all blue letters appearing before the green ones. This recovers \(\omega\) uniquely. The empty diagram gives
		\(\blue^r\green^b\).
		
		Pad the row lengths \(t_1,\ldots,t_b\) of \(\mathcal D\) with zeros and let
		\[
		\tau=(2t_1+1,\ldots,2t_b+1).
		\]
		The diagonal hooks partition \(\mathcal D\), with the \(i\)-th hook containing \(A_i+B_i\) cells. Each green-to-blue transition adds \(2\) to every part to its right. Hence
		\[
		\begin{aligned}
			|\widetilde\pi|
			&=r+b+1+2\sum_{i=1}^m(A_i+B_i)\\
			&=r+b+1+2|\mathcal D|
			=r+1+|\tau|.
		\end{aligned}
		\]
		Thus, for fixed \(r\), we obtain all pairs \((S,\tau)\), where \(S\subseteq\{1,3,\ldots,2r-1\}\) and \(\tau\) is an odd partition with largest part at most \(2r+1\). The length of \(\tau\) determines \(b\), and the sign is \((-1)^{|S|}\).
		
		Choose the smallest odd \(x<2r+1\) appearing in \(S\) or \(\tau\).
		If $x\in S$, move the marked part $x$ from $S$ to
		$\tau$ and remove its mark; otherwise, move one copy
		of $x$ from $\tau$ to $S$ and mark it. The same \(x\) is chosen on the next application and is
		transferred back, so this is a weight-preserving sign-reversing involution.
		At a fixed point \(S=\varnothing\) and \(\tau=((2r+1)^j)\). All \(j\) padded
		row lengths then equal \(r\), so \(\mathcal D\) fills its \(j\)-row,
		\(r\)-column rectangle, allowing zero rows or columns. These objects are
		positive and their weight satisfies
		\[
		n=r+1+j(2r+1)
		\quad\Longleftrightarrow\quad
		2n-1=(2r+1)(2j+1).
		\]
		Each positive divisor \(2r+1\) of \(2n-1\) gives exactly one such object.
		Hence \(D_1(n)=d(2n-1)\).
	\end{proof}
	
	\begin{example}\label{ex:ferrers-word}
		Take \(\pi=((1,3,3,5),(1,3))\). Here \(r=3,\ S=\varnothing\), and
		\(\widetilde\pi=\pi\) is fixed by \(\Psi_1\). After deleting the initial blue \(1\),
		the word with its cuts is \(\green\mid\blue\,\blue\,\green\mid\blue\).
		The suffix counts are \((A_1,B_1)=(3,1)\) and \((A_2,B_2)=(1,0)\).
		The dots identify the diagonal cells.
		\[
		\omega=\green\,\blue\,\blue\,\green\,\blue
		\quad\longleftrightarrow\quad
		\vcenter{\hbox{\setlength{\unitlength}{1pt}\begin{picture}(36,24)
					\put(0,0){\line(1,0){24}}\put(0,12){\line(1,0){36}}
					\put(0,24){\line(1,0){36}}
					\put(0,0){\line(0,1){24}}\put(12,0){\line(0,1){24}}
					\put(24,0){\line(0,1){24}}\put(36,12){\line(0,1){12}}
					\put(6,18){\circle*{2.5}}\put(18,6){\circle*{2.5}}
		\end{picture}}}
		\quad\longleftrightarrow\quad \tau=(7,5).
		\]
		In \((S,\tau)=(\varnothing,(7,5))\) the smallest eligible size is \(5\).
		Moving it to \(S\) gives \((\{5\},(7))\). The new diagram has one row of length
		\(3\), which recovers the word \(\green\mid\blue\,\blue\,\blue\).
		Restoring the blue parts gives the pair
		\[
		((1,3,3,5),(1,3))\ \longleftrightarrow\
		((1,4,5,5),(1)).
		\]
		Both partitions have weight \(16\). Starting on the right transfers the \(5\)
		from \(S\) back to \(\tau\) and recovers the left side.
	\end{example}
	
	\section{The case \texorpdfstring{\((k,m)=(2,3), (2,2)\)}{(k,m)=(2,3) and (2,2)}}\label{sec:three}
	
	In this section, we give a combinatorial proof of Theorem~\thmref{thm:three} and Theorem~\thmref{thm:four} using Lemmas~\thmref{lem:seq} and~\thmref{lem:auxiliary}.
	
	\begin{proof}[Combinatorial proof of Theorem~\thmref{thm:three}]
		Fix \(r\ge0\) and apply the construction in the proof of
		Proposition~\thmref{prop:fixed-blue} with \(k=2\), \(m=3\), and \(d=r+3\).
		On the fixed points of Lemma~\thmref{lem:auxiliary}, we have
		\begin{equation}\label{eq:three-green-bound}
			h=0,\qquad \text{every green part is smaller than }2r+6.
		\end{equation}
		Here \(U\) has even parts at most \(2r\) and
		\(S\subseteq\{3,5,\ldots,2r+1\}\). The weight and sign are
		\[
		r+3+|U|+\sum_{x\in S}x+|G|,\qquad (-1)^{|S|+e_g}.
		\]
		
		Choose the smallest size $x$ occurring among the
		marked even parts of $G$, the odd parts of $G$, the even parts of $U$,
		and the parts of $S$, with
		\[
		x\in\{2,4,\ldots,2r\}
		\quad\text{or}\quad
		x\in\{3,5,\ldots,2r+1\}.
		\]
		
		If $x$ is even, move it from $G$ to $U$ and remove
		its mark if it occurs in $G$; otherwise, move one
		copy from $U$ to $G$ and mark it.
		
		If $x$ is odd, move it from $S$ to $G$ and remove
		its mark if it belongs to $S$; otherwise, move one
		copy from $G$ to $S$ and mark it.
		
		If no such $x$ exists, leave the object unchanged.
		
		These exchanges preserve the weight, reverse the sign, and
		preserve the fixed-point conditions in \eqref{eq:three-green-bound}.
		
		At a fixed point, $
		U=S=\varnothing.$
		Consequently, the blue partition is exactly $
		B=(1^{r+3}).$
		
		Let $a=2r+3$. By \eqref{eq:three-green-bound}, the remaining green parts have sizes among
		\[
		1,\quad a,\quad a+2,\quad a-1,\quad a+1.
		\]
		The odd parts $1,a,a+2$ may repeat, whereas the
		even parts $a-1,a+1$ are distinct.
		
		Thus the remaining objects have the form
		\[
		B=(1^{r+3}),\qquad
		G=(1^u,a^v,(a-1)^\epsilon,
		(a+1)^\eta,(a+2)^w),
		\]
		where $
		u,v,w\geq0,\qquad
		\epsilon,\eta\in\{0,1\}.$
		
		We now construct two further sign-reversing involutions.
		
		\smallskip
		\noindent
		\emph{First involution.}
		
		If \(a-1\) occurs, replace it by \(a-1\) ones. Otherwise, if at least \(a-1\) ones occur, merge \(a-1\) of them into a single part \(a-1\). If neither move applies, leave the partition fixed.
		
		This exchange preserves weight and reverses the sign.
		It is an involution, since the same exchange is
		reversed on the next application.
		
		Its fixed points satisfy
		\begin{equation}\label{eq:three-ones}
			a-1\notin G,\qquad 0\leq u\leq a-2.
		\end{equation}
		
		\smallskip
		\noindent
		\emph{Second involution.}
		
		We work only with the objects satisfying \eqref{eq:three-ones}.
		If $a+1$ occurs,% if $u$ is even, remove $a+1$ and insert one $a$ and one $1$; if $u$ is odd, remove one $a+1$ and one $1$, insert one $a+2$;
		\begin{equation}\label{eq:three-forward}
			\begin{array}{c|c|c}
				&\text{remove}&\text{insert}\\ \hline
				u\text{ even}&a+1&a,\ 1\\
				u\text{ odd}&a+1,\ 1&a+2.
			\end{array}
		\end{equation}
		
		If $a+1$ does not occur,% if $u$ is odd and $a$ occurs, remove one $a$ and one $1$, insert one $a+1$; if $u$ is even and $a+2$ occurs, remove one $a+2$, insert one $a+1$ and one $1$.
		\begin{equation}\label{eq:three-backward}
			\begin{array}{c|c|c}
				&\text{remove}&\text{insert}\\ \hline
				u\text{ odd and }a\text{ occurs}&a,\ 1&a+1\\
				u\text{ even and }a+2\text{ occurs}&a+2&a+1,\ 1.
			\end{array}
		\end{equation}
		Otherwise, leave the
		partition unchanged.
		
		The two cases in \eqref{eq:three-backward} are mutually exclusive and reverse the corresponding operations in \eqref{eq:three-forward}. Each exchange preserves weight and changes the number of even parts by one.
		
		It also preserves \eqref{eq:three-ones}. Indeed, since $a$ is odd, an even
		$u$ satisfies $u\leq a-3$, while an odd $u$ satisfies
		$u\geq1$. Hence the changes $u\mapsto u+1$ and
		$u\mapsto u-1$ remain within the range in \eqref{eq:three-ones}.
		
		At a fixed point, $a+1$ is absent; moreover, $a+2$
		is absent if $u$ is even, and $a$ is absent if $u$
		is odd. Therefore the fixed points are precisely
		\begin{equation}\label{eq:three-fixed}
			\begin{aligned}
				B&=(1^{r+3}), & G&=(1^{2i},a^j),\\
				B&=(1^{r+3}), & G&=(1^{2i+1},(a+2)^j),
			\end{aligned}
			\qquad 0\leq i\leq r,\quad j\geq0.
		\end{equation}
		All fixed points have positive sign.
		
		We combine the involutions by applying, in order, the first one that moves the given object. Since each involution preserves the fixed-point conditions of all preceding stages, the same involution reverses the move when applied again. Thus we obtain a weight-preserving, sign-reversing involution whose fixed points are precisely those listed in \eqref{eq:three-fixed}.
		
		For \(n=1,2\), the original set is empty. For \(n\geq3\), taking \(r=n-3\) and \(i=j=0\) in the first line of \eqref{eq:three-fixed} gives a positive fixed point \(((1^n),\varnothing)\). Hence \(C'(2,3,n)>0\) for all \(n\geq3\).

	\end{proof}

	\begin{example}\label{ex:aux-path}
		Take \((B,G)=((3,3,3),(4,6))\), of weight \(19\). Here \(r=0\),
		\(d=3\), \(h=1\), and \(U=S=\varnothing\). By \eqref{eq:aux-I-fixed} the auxiliary
		partition is \(H=(6)\). Starting at this fixed point of \(I\),
		we alternate \(J\) and \(I\) until we reach the next fixed point of \(I\).
		\[
		\begin{array}{c|c|c}
			\text{operation just applied}&G&H\\ \hline
			\text{start}&(4,6)&(6)\\
			J&(4)&(6,6)\\
			I&\varnothing&(8,8)\\
			J&(8)&(8)\\
			I&(2,8)&(6)\\
			J&(2,6,8)&\varnothing
		\end{array}
		\]
		At the first \(I\)-step, \(h=2\), and moving the green \(4\) into \(V\)
		obtains \(V=(4)\) and \(H=(8,8)\). At the second
		\(I\)-step, \(h=1\) and \(H=(8)\) corresponds to \(V=(2)\).
		Moving this \(2\) into \(G\) obtains \(H=(6)\).
		At the endpoint \(H=\varnothing\), so \(h=0\) and the  blue
		smallest part is $1$. Thus the exchange is 
		\[
		((3,3,3),(4,6))\ \longleftrightarrow\
		((1,1,1),(2,6,8)).
		\]
		They have two and three even parts, respectively. %Starting on the
		%right retraces the table from bottom to top and recovers the left side.
	\end{example}
	\begin{proof}[Combinatorial proof of Theorem~\thmref{thm:four}]

		Fix \(r\ge0\). With \(k=m=2\) and \(d=r+2\), the construction in
		the proof of Proposition~\thmref{prop:fixed-blue} gives \(h=0\) and
		green parts smaller than \(2r+4\) after the first cancellation.
		As in the preceding proof, exchange even parts of sizes
		\(2,4,\ldots,2r\) between \(U\) and \(G\), and odd parts of sizes
		\(3,5,\ldots,2r+1\) between \(S\) and \(G\), choosing the smallest
		available size. The fixed points of these exchanges have the form
		\[
		B=(1^{r+2}),\qquad
		G=(1^u,(a-1)^\epsilon,a^v),
		\]
		where $a=2r+3$, $u,v\geq0$, and $\epsilon\in\{0,1\}$.
		
		The only possible even green part is $a-1$. If it occurs, replace it by $a-1$ ones; conversely, if $a-1$ is absent and at least $a-1$ ones occur, merge $a-1$ of them into one part. This gives a sign-reversing involution. Its fixed points are
		\[
		B=(1^{r+2}),\qquad G=(1^u,a^v),
		\]
		where $0\leq u\leq 2r+1$ and $v\geq0$.
		All fixed points have positive sign.
		
		For every $n\geq2$, taking $r=n-2$ and $u=v=0$ gives the positive fixed point
		\[
		(B,G)=((1^n),\varnothing).
		\]
		Since the original set is empty for $n=1$, we conclude that
		\[
		C'(2,2,1)=0,\qquad C'(2,2,n)>0\quad(n\geq2).
		\]

	\end{proof}
	
		\section*{Funding Declaration}
	This work is supported by National Key Research and Development Program of China
	(2023YFA\allowbreak1009401).
	
	\section*{Declarations}
	\noindent\textbf{Ethics declaration:} Not applicable.
	
	\noindent\textbf{Ethics, Consent to Participate, and Consent to Publish declarations:}
	Not applicable.
	
	\noindent\textbf{Competing Interest declaration:}
	The authors declare that there are no competing interests.
	
	\section*{Declaration of the Use of AI.}
	
	ChatGPT 6 was used to suggest an initial approach to Lemma~\thmref{lem:fixed-points}. The main mathematical constructions and proofs were developed by the authors.

\end{document}